\documentclass[12pt,oneside,reqno]{amsart}

\newtheorem{theorem}{Theorem}[section]
\newtheorem{lemma}[theorem]{Lemma}
\newtheorem{proposition}[subsection]{\bf Proposition}

\theoremstyle{definition}

\newtheorem{example}[theorem]{Example}

\theoremstyle{remark}

\usepackage{enumerate}
\usepackage{enumitem}
\usepackage{bm}
\usepackage{hyperref}
\newtheorem{corollary}{Corollary}[section]

\numberwithin{equation}{section}  
\def \C{\mathbb{C}}

\def \N{\mathbb{N}}

\def \Q{\mathbb{Q}}

\def \Z{\mathbb{Z}}

\def\house#1{\setbox1=\hbox{$\,#1\,$}%
\dimen1=\ht1 \advance\dimen1 by 2pt \dimen2=\dp1 \advance\dimen2 by 2pt
\setbox1=\hbox{\vrule height \dimen1 depth\dimen2\box1\vrule}%
\setbox1=\vbox{\hrule\box1}%
\advance\dimen1 by .4pt \ht1=\dimen1
\advance\dimen2 by .4pt \dp1=\dimen2 \box1\relax}
\begin{document}
	
\title{The quotient problem for multi-recurrence sequences}
\author{Parvathi S Nair and S. S. Rout}%
\address[Parvathi S Nair]{Department of Mathematics, National Institute of Technology Calicut, 
Kozhikode-673 601, India.}
\email[]{parvathisnair60@gmail.com, parvathi\_p220245ma@nitc.ac.in}
\address[S. S. Rout]{Department of Mathematics, National Institute of Technology Calicut, 
Kozhikode-673 601, India.}
\email[]{sudhansu@nitc.ac.in}
\bigskip
\begin{abstract}  
Let $\{U({\bf n})\}$ and $\{V({\bf n})\}$ be non-degenerate multi-recurrence sequences such that the set of tuples $\bm{n}$ satisfying $U({\bf n})V({\bf n})=0$ is finite, and let $\mathcal{R}$ denote a finitely generated subring of $\C$. Let
\[\mathcal{M}:=\Big\{{\bf n}\in \N^t:  V({\bf n})\neq 0, \frac{U({\bf n})}{V({\bf n})}\in \mathcal{R} \Big\}.\]
In this paper, we prove that if the set of all ${\bf n}\in \N^t$ which does not belong to $\mathcal{M}$ is a finite set, then there exists a polynomial $P$ such that $P({\bf n})U({\bf n})/V({\bf n})$ and $V({\bf n})/P({\bf n})$ are multi-recurrences. 

\end{abstract}
\maketitle
	
\section{introduction}
Let $t$ be a natural number and $V_t$ be the vector space of functions $U:\Z^t\rightarrow\C$. An element $U$ of $V_t$ is called a multi-sequence and its value at ${\bf k}\in \Z^t$ is denoted as $U_{\bf k}$. Let $R_t$ be the ring $\C[Z_1^{\pm},\ldots, Z_t^{\pm}]$, the elements of $R_t$ are referred to as generalised polynomials, and the elements 
\[{\bf Z}^{\bf m}=Z_1^{m_1}\cdots Z_t^{m_t}\]
as monomials. It is clear that $R_t$ is a vector space over $\C$ and $R_t$ acts on $V_t$ as follows. For 
\[\mathcal{P}({\bf Z})=\sum_{\bf m}c_{\bf m}{\bf Z}^{\bf m}\in R_t, \mbox{and}\;\; U\in V_t,\]
we let $\mathcal{P}U$ be the multi-sequence with its value at ${\bf k}$ as 
\[(\mathcal{P}U)_{\bf k}=\sum_{\bf m}c_{\bf m}U_{\bf k+m}.\]
In particular, $({\bf Z}^{\bf m}U)_{\bf k}=U_{\bf k+m}$. It is evident that $\mathcal{P}U$ is bilinear in the vector spaces $R_t$ and $V_t$. Given an element $U\in V_t$, the set
\[\{\mathcal{P}\in R_t: \mathcal{P}U=0\}\] form an ideal $I(U)$ of $R_t$. An element $U\in V_t$ is said to be a multi-recurrence sequence if $R_t/I(U)$ is a finite-dimensional vector space and the dimension is called the order of $U$ (for more details, see \cite{schmidtmulti}).

For an arbitrary $t\in \N$, a polynomial-exponential type function is a function $f:\Z^t\rightarrow\C$ of the form 
\begin{equation}\label{polyexp}
f({\bf n})=f(n_1,\ldots, n_t)=\sum_{i=1}^q P_i({\bf n})\bm{\alpha}_{i}^{\bf n}   
\end{equation}
where $P_i \in \C[X_1,\ldots, X_t]$ and
\[\bm{\alpha}_{i}^{\bf n}=\alpha_{i1}^{n_1}\cdots\alpha_{it}^{n_t}\]
with non-zero $\alpha_{ij}$ for $1\leq i \leq q, 1\leq j \leq t$. An element $U \in V_t$ is said to be of polynomial-exponential type if $U_{\bf n}=f({\bf n})$ for some $f$ given in \eqref{polyexp}. It is a known result that an element $U \in V_t$ of polynomial-exponential type is a multi-recurrence sequence \cite[Theorem 2.1]{schmidtmulti}. Here, $\bm{ \alpha}_i=(\alpha_{i1},\ldots, \alpha_{it})$ are called roots and $P_i$ are called coefficients of recurrence \eqref{polyexp}. We say $U_{\bf n}$ is defined over a field $F$ if the coefficients and the bases $\alpha_{i1}, \ldots, \alpha_{it}$ are elements of $F$ for $i=1\ldots, q$.  Note that, when we put $t=1$, we get the usual notion of linear recurrence sequences. We refer the reader to (\cite{evertse}, \cite{shorey}) for the general theory of linear recurrences.

Diophantine equations involving recurrences are a prominent area of research (see \cite{gcd}, \cite{kthroot}, \cite{zannier}). Let $U$ and $V$ be linear recurrences and let $R$ be a finitely generated subring of $\C$. Define the following set of natural numbers  
\[\mathcal{N}=\Big\{n\in \N: V(n)\neq 0, \frac{U( n)}{V(n)}\in R \Big\}.\]
Suppose that the roots of $U$ and $V$ generate a torsion-free multiplicative group.
The condition $V(n)\neq 0$ along with torsion free is satisfied for infinitely many $n\in \N$, by the Skolem-Mahler-Lech theorem.

Given recurrences $U$ and $V$, the Hadamard
quotient $U(n)/V(n)$ is not a recurrence in general. A necessary condition
for being a recurrence is that all the values $U(n)/V(n), n\in \mathbb{N}$, lie in a finitely generated ring. The converse implication
was conjectured by Pisot and proved by van der Poorten is the {\it Hadamard-quotient theorem}, which states that if $\mathcal{N}$ contains all sufficiently large integers, then $U/V$ is itself a linear recurrence sequence (\cite{Rumely}, \cite{vdP2}). Corvaja and Zannier \cite[Theorem 2]{corv} obtained the following more general extensions of the {\it Hadamard-quotient theorem} by using Schmidt's subspace theorem. This result extends the previous results of van der Poorten and the authors (\cite{corv1998}, \cite{vdP2}).
\begin{theorem}[\cite{corv}]\label{thm0}
If $\mathcal{N}$ is an infinite set, then there exists a polynomial $P(x)\in \C[x]$ such that the sequences $P(n)U(n)/V(n)$ and $V(n)/P(n)$  are linear recurrences.
\end{theorem}
It is clear that the conclusions of Theorem \ref{thm0} are the best possible. This can be viewed by considering \[U(n)=2^n, \quad V(n)=n(1/2)^n.\] If $n$ is a power of 2, then 
\[\frac{2^n}{n(1/2)^n}=\frac{4^n}{n}.\]
So in this case, we can choose $P(n)=n$, and hence the theorem is verified. Also note that $2^n/n(1/2)^n$ cannot be a linear recurrence unless we multiply by a suitable polynomial $P$.

There is a close connection between the Hadamard-quotient theorem and the greatest common divisor (gcd) estimate for linear recurrences (see \cite{gcd, levin, Zhen, corvaja2005}). In $2020$, Grieve and Wang \cite{gcd} obtained a moving form, in the sense of \cite{Ru1997}, of \cite[Theorem 1.11]{levin} and thereby derived consequences for the greatest common divisors of pairs of linear recurrence sequences defined over a number field.  Granville \cite{Granville2022} classified all linear division sequences in integers, which was a problem going back to the $1930$s. He also proved that if two
linear division sequences have a large common factor infinitely often, then they are
each divisible by a common linear division sequence on some arithmetic progression. 

In addition, problems concerning perfect $d$-th powers in a recurrence sequence have also attracted many authors. In this direction, Pisot formulated a ``$d$-root conjecture"  as follows: If all the values $U(n)$ of a recurrence are $d$-th powers in a given field, then $U$ is identically a $d$-th power of a recurrence. In \cite{kthroot}, Rumely
and van der Poorten used specialization arguments to prove that it is sufficient to prove in the case of a number field. In 2000, Zannier \cite{dthroot} gave a more general proof of Pisot's conjecture. In particular, he proved that if a recurrence $U_n$ is the $d$-th power in a fixed number field for all $n$, then it is identically equal to the $d$-th power of a linear recurring sequence.


The theory of multi-recurrences is also an interesting area of research (\cite{Fuchus}, \cite{Growth}, \cite{Fuchus2026}). In \cite{Fuchus}, Fuchs considered the following polynomial-exponential function
\[G_{{\bf n}}^{(0)}y^{d}+G_{{\bf n}}^{(1)}y^{d-1}+\cdots+G_{{\bf n}}^{(d)}=0,\] where $G_{{\bf n}}^{(i)}$ are multi-recurrences and ${\bf n}=(n_1,\dots, n_k)$. Under certain conditions, he proved that there exist only finitely many multi-recurrences $H_{{\bf n}}^{(1)},\ldots, H_{{\bf n}}^{(s)}$ such that for all solutions $(n_1,\dots, n_k, y)\in \N^k\times \Z$, we have either $H_{{\bf n}}^{(i)}=0$ or $y=H_{{\bf n}}^{(j)}$ for some $1\leq i,j \leq s$, respectively. In \cite{Growth}, Fuchs and  Heintze gave a complete proof for the bound on the growth of multi-recurrences. They established a bound for the size of multi-recurrence depending on some index $i_0$ satisfying the condition that there exists no subset $I$ containing $i_0$ such that the sub-sum on $I$ vanishes. 

The objective of the present paper is to study {\it Hadamard-quotient theorem} for multi-recurrence sequences. As the main result, we prove this for number fields and, as a corollary, extend it to the general case. For the generalisation part, we use specialisation arguments produced by van der Poorten and Rumely (\cite{Rumely}). 

The recurrence $U({\bf n})$ satisfying \eqref{polyexp} is said to be non-degenerate if there exists no ${\bf n}\neq {\bf 0}$ such that $\bm{\alpha}_i^{\bf n}=\bm{\alpha}_j^{\bf n}$ for every $1\leq i<j\leq q$. 

Let $U({\bf n}), V({\bf n})$ be multi-recurrences and $\mathcal R$ be a finitely generated subring of $\C$. Let 
\[\mathcal{M}=\Big\{{\bf n}=(n_1,\ldots, n_t)\in \N^t:  V({\bf n})\neq 0, \frac{U({\bf n})}{V({\bf n})}\in \mathcal{R} \Big\}\]
and 
\begin{equation}\label{zeroset}
\mathcal{Z}=\{{\bf n}=(n_1,\ldots, n_t)\in \N^t:  U({\bf n})V({\bf n})=0\}    
\end{equation}
The main result of this paper is as follows.

\begin{theorem}\label{thm1}
Let $U({\bf n}), V({\bf n})$ be non-degenerate multi-recurrence sequences defined over a number field $K$ such that the cardinality of $\mathcal{Z}$ in \eqref{zeroset} is finite. Assume that the bases for their roots generate a torsion-free multiplicative group. Let $\mathcal R\subset K$ be a finitely generated subring. Assume that for all but finitely many tuples ${\bf n}\in \N^t$, $V({\bf n})\neq 0$, and $U({\bf n})/V({\bf n}) \in \mathcal R$. Then there exists non-zero polynomial $P({\bf X}) \in \mathbb{C}[{\bf X}]$ such that both the sequences ${\bf n } \mapsto P({\bf n})U({\bf n})/V({\bf n})$ and ${\bf n} \mapsto V({\bf n})/P({\bf n})$ are multi-recurrences.
\end{theorem}
The following example illustrates Theorem \ref{thm1}.

\begin{example}
Consider $K=\Q(i)$ and $\mathcal R=\Z[i]$. The recurrences 
\[U(n_1,n_2,n_3)=(n_1+n_2)n_32^{n_1}3^{n_2} \text{ and } V(n_1,n_2,n_3)=i6^{n_3}\] are defined over $\Q(i)$.
Here, the bases for the roots of $U$ and $V$ generate the torsion-free group $\langle 2,3\rangle$. Also, there is no tuples $(n_1,n_2,n_3)$ such that \[U(n_1,n_2,n_3)V(n_1,n_2,n_3)=0.\] 
For the set of tuples of the form $(n_1,n_1,n_1), n_1\in \N$, we have 
\[\frac{U(n_1,n_2,n_3)}{V(n_1,n_2,n_3)}=\frac{2n_1^2 6^{n_1}}{i6^{n_1}}=-i2n_1^2 \in \Z[i].\]
The polynomial $P(X)=i$ satisfies the conclusions of Theorem \ref{thm1}. That is,
\begin{align*}
\frac{P(n_1,n_2,n_3)U(n_1,n_2,n_3)}{V(n_1,n_2,n_3)}&=\frac{i(n_1+n_2)n_32^{n_1}3^{n_2}}{i6^{n_3}}\\&=(n_1+n_2)n_32^{n_1}3^{n_2}(1/6)^{n_3}    
\end{align*}
and 
\begin{equation*}
\frac{V(n_1,n_2,n_3)}{P(n_1,n_2,n_3)}=\frac{i6^{n_3}}{i}=6^{n_3}    
\end{equation*}
are multi-recurrences over $\Q(i)$.
\end{example}

Using specialisation arguments, we can obtain the following more general result as a consequence of Theorem \ref{thm1}.

\begin{corollary}\label{cor1}
Let $U({\bf n})$ and $V({\bf n})$ be non-degenerate multi-recurrence sequences such that the cardinality of $\mathcal{Z}$ in \eqref{zeroset} is finite. Also, assume that the bases for their roots generate a torsion-free multiplicative group. Let $\mathcal R$ be a finitely generated subring of $\mathbb{C}$. Assume that for all but finitely many tuples ${\bf n}\in {\N}^t$, $V({\bf n})\neq 0$, and $U({\bf n})/V({\bf n}) \in \mathcal R $. Then there exists a non-zero polynomial $P({\bf X}) \in \mathbb{C}[{\bf X}]$ such that both the sequences ${\bf n } \mapsto P({\bf n})U({\bf n})/V({\bf n})$ and ${\bf n} \mapsto V({\bf n})/P({\bf n})$ are multi-recurrences.
\end{corollary}

The organization of this paper is as follows. In Section \ref{sec2}, we give a definition of the Weil height $h$ and various results needed for the proofs of the above theorem. In Section \ref{sec-main}, we prove Theorem \ref{thm1} and present specialization arguments for Corollary \ref{cor1}. To prove our results, we adopt techniques from \cite{corv}.

\section{Preliminaries}\label{sec2}
\subsection{Heights and Schmidt's subspace theorem }
Let $K\subset \mathbb{C}$ be a number field. Let $M_K$ be the set of places of $K$ and $M_K^{\infty}$ be the set of all archimedean places of $K$ and $M_K^0 = M_K\setminus M_K^{\infty}$.
Let $S$ be a finite set of places of $K$ containing $M_K^{\infty}$. The ring of $S$-integers is 
\[\mathcal{O}_{K, S} := \{u\in K: |u|_v \leq  1  ~~ \forall v \notin S\}\]
and the group of $S$-units is defined as
\[ \mathcal{O}_{K, S}^{\times} := \{u\in K: |u|_v = 1  ~~ \forall v \notin S\}.\]
The absolute logarithmic Weil height $h(x)$ is defined as
$$
h(x):=\sum_{\omega\in M_K}\log \mbox{ max}\{1,|x|_\omega\} \mbox{ for all } x\in K.
$$
Note that this height is independent of the choice of the number field $K$ containing $x$. For a non-zero vector $\textbf{x} =(x_1,\ldots,x_n)\in K^n$  and for a place $\omega\in M_K$, the absolute value is defined by 
$$
|\textbf{x}|_\omega:=\mbox{max}\{|x_1|_\omega,\ldots,|x_n|_\omega\}.
$$
Moreover, logarithmic height,  $h(\textbf{x})$, is defined by 
$$
h(\textbf{x}):=\sum_{\omega\in M_K}\max \{\log |\textbf{x}|_{\omega}\}.
$$
	
Now we are ready to state a more general version of Schmidt's subspace theorem, which was formulated by Schlickewei \cite[Theorem 1D]{Subspace}.	

\begin{theorem}[Subspace Theorem] \label{schli}
Let $K$ be a number field and $N \geq 1$ be an integer. Let $S$ be a finite set of places of $K$ that contains all the archimedean places of $K$.  For each $v \in S$, let $L_{v,1}, \ldots, L_{v,N}$ be linearly independent linear forms in variables $X_1,\ldots,X_N$ with coefficients in $K$. For any $\varepsilon>0$, the set of solutions $\mathbf{x} \in \mathcal{O}_{K, S}^N$ to the inequality 
\begin{equation*}
\log  \Big(\prod_{v\in S}\prod_{i=1}^N {|L_{v, i}(\mathbf{x})|_v}\Big)< -\varepsilon h({\bf x)}
\end{equation*}
lies in a finite union of hyperplanes of $K^N$ defined over $K$.
\end{theorem}

The following lemma is essential in proving our result. This says that the divisibility properties of multi-recurrence sequences, such as co-primality, can be understood in the same sense as in the ring 
\[\C[X_1,\ldots, X_t, T_{11}^{\pm}, \ldots, T_{1t}^{\pm}, \ldots, T_{r1}^{\pm}, \ldots, T_{rt}^{\pm}].\]

\begin{lemma}\label{lem2.2}
Let $\Gamma \subset \C^{\times}$ be a torsion-free multiplicative subgroup of rank $r\geq 1$. The ring of multi-recurrences whose roots have bases belonging to $\Gamma$ is isomorphic to the ring 
\[\C[X_1,\ldots, X_t, T_{11}^{\pm}, \ldots, T_{1t}^{\pm}, \ldots, T_{r1}^{\pm}, \ldots, T_{rt}^{\pm}].\]
In particular, it is a unique factorisation domain.
\end{lemma}	
\begin{proof}
Proof is similar to the proof of \cite[Lemma 2.1]{corv}. We denote the generators of $\Gamma$ by $\gamma_1, \ldots, \gamma_t$. 
The map that associates the variable $X_j (j=1,\ldots, t)$ with the function $(n_1,\ldots, n_t)\mapsto n_j$ and the variable $T_{ij} (i=1,\ldots,r; \hspace{0.1cm} j=1,\ldots, t)$ with the exponential function $(n_1,\ldots, n_t)\mapsto \gamma_i^{n_j}$ is the ring isomorphism here.   
\end{proof}
\section{Proof of Main Results}\label{sec-main}
\subsection{A key result}
The following proposition is the key result to prove Theorem \ref{thm1}. 
\begin{proposition}\label{prop}
Let $K$ be a number field, $S$ be a finite set of places of $K$ that contains all the archimedean ones. Let $U({\bf n})$ and $V({\bf n})$ be non-degenerate multi-recurrence sequences defined over $K$ such that the cardinality of $\mathcal{Z}$ in \eqref{zeroset} is finite. Suppose that the bases for the roots of $U$ and $V$ generate a torsion-free multiplicative subgroup $\Gamma$ of $K^{\times}$. Also, suppose that $U({\bf n})$ and $V({\bf n})$ are co-prime with respect to $\Gamma$ and that $V$ has more than one root. Then the set of tuples 
\begin{equation}\label{eq 1}
\mathcal{M}= \left\{{\bf n}=(n_1,\ldots, n_t) \in \N^t : \frac{U({\bf n})}{V({\bf n})} \in \mathcal{O}_{K, S} \right\} 
\end{equation}
is finite.
\end{proposition}
\begin{proof}
Without loss of generality, we may choose $S$ sufficiently large so that it is a finite set of places of $K$ that contains all the archimedean places and such that all bases for the roots and non-zero coefficients of $U$ and $V$ are $S$-units in $K$. By assumption, we have the bases for the roots of recurrences $U$ and $V$ generate a torsion-free multiplicative subgroup $\Gamma$ of $K^{\times}$ and $V$ has more than one root. 

Let $\bm {\beta}_i=(\beta_{i1},\ldots, \beta_{it})$ and $\bm{ \beta}_j=(\beta_{j1},\ldots, \beta_{jt})$ be any two distinct roots of $V$. Suppose that there exist two different bases $\beta_{ik}, \beta_{jl}$ with their ratio being a root of unity for some $k,l \in \{1,\ldots, t\}$. We have $\beta_{ik}, \beta_{jl}\in \Gamma$ and $\Gamma$ is a torsion-free multiplicative group. This gives a contradiction. In a similar way, we can verify that the ratio of different bases of the same root cannot also be a root of unity. Assume that the $\nu$-adic absolute value of $\beta_{ik}$ and $\beta_{jk}$ are the same for all $\nu\in M_K$ and for some $k\in \{1,\ldots, t\}$. Then, the ratio $\beta_{ik}/\beta_{jk}$ is a root of unity, which contradicts the torsion-free condition. Hence, there exists a place $v$ such that the $v$-adic absolute value of any two roots $\bm {\beta}_i$ and $\bm {\beta}_j$ are different. Fix this $v$. If $v\notin S$, then the absolute value of each root will be $1$. Hence, $v\in S$. Now, we choose $\bm{\beta}=(\alpha_1,\ldots, \alpha_t)$ with the property that $\alpha_j$ is the base element such that 
\[|\alpha_j|_v=\max_{1\leq i \leq q}\{|\beta_{ij}|_v.\]
For simplicity, we replace $U({\bf n})$ by $U({\bf n})/\bm {\beta}^n$ and $V({\bf n})$ by $V({\bf n})/\bm {\beta}^n$. This will result in the case when the maximal $v$-adic absolute value of the roots of $V({\bf n})$ is one. Using this, we can write $V({\bf n})$ as 
\[V({\bf n})=V_1({\bf n})-W({\bf n}),\]where all the roots of the multi-recurrence $V_1({\bf n})$ have $v$-adic absolute value one and all the roots of the multi-recurrence $W({\bf n})$ have $v$-adic absolute value strictly less than one. Also, note that the set of ${\bf n}\in \N^t$ with $V_1({\bf n})=0$ is finite.

We let 
\begin{equation}\label{n}
\max({\bf n}):=\max\{n_1,\ldots, n_t\}.   
\end{equation} 
Here, $W({\bf n})$ is a multi-recurrence with roots having $v$-adic absolute value strictly less than $1$, so $W({\bf n})=\sum_{i=1}^t Q_i({\bf n})\bm{\alpha}_{i}^{\bf n}$ for some $Q_i\in \C[X_1,\ldots, X_t]$ and roots $\bm{\alpha}_{i}$ with $|\bm{\alpha}_{i}|_v<1$.
Hence, we can find a positive real number $\delta<1$ such that 
\begin{align}\label{eq2}
\begin{split}
|W({\bf n})|_v&=\Big|\sum_{i=1}^t Q_i({\bf n})\bm{\alpha}_{i}^{\bf n}\Big|_v \leq \sum_{i=1}^t \Big|Q_i({\bf n})\Big|_v\Big|\bm{\alpha}_{i}^{\bf n}\Big|_v \\& < t \max_i \{|Q_i({\bf n})|_v\}\delta^{\max({\bf n})}<c_1\delta^{\max({\bf n})}
\end{split}
\end{align}
for some constant $c_1$.

Consider the subgroup $\Gamma^*$ of the free abelian multiplicative group $\Gamma$ formed with elements of $v$-adic absolute value $1$. Since $\Gamma/\Gamma^*$ is torsion-free, $\Gamma^*$ is a primitive subgroup. Then there exists a basis $\beta_1,\ldots,\beta_r$ for $\Gamma$ such that $\beta_1,\ldots,\beta_p$ forms a basis for $\Gamma^*$.
\par
Since the roots of $V_1$ lie in $\Gamma^*$ and we may write 
\begin{equation}\label{eq11}
 V_1({\bf n})=f(n_1,\ldots, n_t, \beta_1^{n_1},\ldots, \beta_1^{n_t}, \ldots, \beta_p^{n_1},\ldots, \beta_p^{n_t}),   
\end{equation}
where $f\in K[X_1,\ldots, X_t, T_{11}^{\pm},\ldots, T_{1t}^{\pm}, \ldots, T_{p1}^{\pm},\ldots, T_{pt}^{\pm}]$. We may assume that $f$ is a polynomial in its arguments by multiplying both $U$ and $V$ by a suitable power of $\beta_1^{n_1}\cdots \beta_1^{n_t} \cdots \beta_p^{n_1}\cdots \beta_p^{n_t}$. Let $D$ be the total degree of the polynomial $f$. 
\par 

Set $e_{\bf n}:=\frac{U({\bf n})}{V({\bf n})}$ for $V({\bf n}) \neq 0$. On the contrary, assume that there exists an infinite set $\mathcal{M}$ with 
\[\mathcal{M}=\{{\bf n}\in \N^t: V({\bf n}) \neq 0, e_{\bf n}\in \mathcal{O}_{K, S}\}.\] 

\par 
Now fix a positive integer $m$ and then we will estimate $V_1({\bf n})^m$ as follows,
\begin{align*}
V_1({\bf n})^m&= \Big(V({\bf n})+W({\bf n})\Big)^m\\&=V({\bf n})\left(\sum_{i=0}^{m-1}\binom{m}{i}V({\bf n})^{m-1-i}W({\bf n})^i\right)+W({\bf n})^m.
\end{align*}
Thus,
\begin{align*}
V_1({\bf n})^me_{\bf n}&=V_1({\bf n})^m\frac{U({\bf n})}{V({\bf n})}\\&=U({\bf n})\left(\sum_{i=0}^{m-1}\binom{m}{i}V({\bf n})^{m-1-i}W({\bf n})^i\right)+W({\bf n})^m\frac{U({\bf n})}{V({\bf n})}
\end{align*}
and this implies with \eqref{eq2}
\begin{align}\label{eq3}
\begin{split}
\Bigg|V_1({\bf n})^me_{\bf n}-&U({\bf n})\left(\sum_{i=0}^{m-1}\binom{m}{i}V({\bf n})^{m-1-i}W({\bf n})^i\right)\Bigg|_v\\
&=|W({\bf n})^me_{\bf n}|_v < c_2\delta^{ \max({\bf n})\cdot m}|e_{\bf n}|_v.
\end{split}
\end{align}
Denote 
\[{\bf g}_i=(g_{1i},\ldots, g_{pi})\in \Z_{\geq 0}^p,  \;\;\;  {\bf g}=({\bf g}_1,\ldots, {\bf g}_t)\in {(\Z^p_{\geq 0}})^{t}.\]
and
\[{\bf b}_i=(b_{1i},\ldots, b_{pi})\in \Z_{\geq 0}^p,  \;\;\;  {\bf b}=({\bf b}_1,\ldots {\bf b}_t)\in {(\Z^p_{\geq 0}})^{t},\]
for $i=1,\ldots, t$.
Now fix positive integers $h_1,\ldots, h_t$ such that  
\[ g_{1i}+\cdots+g_{pi} \leq h_i \;\;\;  \mbox{ for every } i=1,\ldots, t\]
and another set of positive integers $k_1,\ldots, k_t$ such that for every ${\bf z}=(z_1,\ldots, z_t) \in {(\Z_{\geq 0}})^{t}$, $z_i<k_i$ for $i=1,\ldots, t$. Let $k=k_1+\cdots+ k_t$. We will determine these positive integers later. 
Now, for all ${\bf g}$ and ${\bf z}$ satisfying the above conditions, we define 
\begin{align}\label{eq 4}
\begin{split}
&\Psi_{{\bf g},{\bf z}}({\bf n})\\&:=\Bigg(V_1({\bf n})^me_{\bf n}-U({\bf n})\left(\sum_{i=0}^{m-1}\binom{m}{i}V({\bf n})^{m-1-i}W({\bf n})^i\right)\Bigg){\bf n}^{\bf z}\prod_{i=1}^t\underline{\bm{\gamma}}^{n_i{\bf g}_i}\\& =\Bigg(V_1({\bf n})^me_{\bf n}+ H({\bf n})\Bigg){\bf n}^{\bf z}\prod_{i=1}^t\underline{\bm{\gamma}}^{n_i{\bf g}_i},
\end{split}
\end{align}
where we set
$H({\bf n}):=-U({\bf n})\left(\sum_{i=0}^{m-1}\binom{m}{i}V({\bf n})^{m-1-i}W({\bf n})^i\right)$, 
$\underline{\bm{\gamma}}^{(a_1,\ldots,a_p)}=\beta_1^{a_1}\cdots \beta_p^{a_p}$ and ${\bf n}^{\bf z}=n_1^{z_1}\cdots n_t^{z_t}$. Using \eqref{n}, we have $\max({\bf n})$ is an integer, and $|\max({\bf n})|_v \leq \max({\bf n})$. Thus,
\[|{\bf n}^{\bf z}|_v\leq |\max({\bf n})|^{z_1}\cdots |\max({\bf n})|^{z_t}\leq (\max({\bf n}))^k.\]
Now using \eqref{eq3} and the fact that $|\beta_i|_v=1$ for $i=1,\ldots, p$, we get 
\begin{equation}\label{eq5}
 |\Psi_{{\bf g},{\bf z}}({\bf n})|_v <c_2 \delta^{\max({\bf n})\cdot m}(\max({\bf n}))^k.  
\end{equation}
Recall from \eqref{eq11} that $V_1$ is a polynomial \[f(n_1,\ldots, n_t, \beta_1^{n_1},\ldots, \beta_1^{n_t}, \ldots, \beta_p^{n_1}, \ldots, \beta_p^{n_t})\] of degree less than or equal to $D$. Hence, $f$ can be written in the form
\begin{align*}
f(n_1,\ldots, n_t, &\beta_1^{n_1},\ldots, \beta_1^{n_t}, \ldots, \beta_p^{n_1},\ldots, \beta_p^{n_t})\\&=\sum_{{\bf i}} a_{\bf i}n_1^{i_{01}}\cdots n_t^{i_{0t}}\beta_1^{n_1i_{11}}\cdots \beta_1^{n_ti_{1t}}\cdots \beta_p^{n_1i_{p1}}\cdots \beta_p^{n_ti_{pt}},
\end{align*}
where summation runs over the vector, 
\[{\bf i}=(i_{01},\ldots, i_{0t}, i_{11}, \ldots, i_{1t},\ldots, i_{p1},\ldots, i_{pt}).\]
Then the first term on the right side of \eqref{eq 4} can be written as 
\begin{align}\label{eq 7}
 \begin{split}
&V_1({\bf n})^me_{\bf n}{\bf n}^{\bf z}\prod_{i=1}^t\underline{\bm{\gamma}}^{n_i{\bf g}_i}\\&=\Big(f(n_1,\ldots, n_t, \beta_1^{n_1},\ldots, \beta_1^{n_t}, \ldots, \beta_p^{n_1},\ldots, \beta_p^{n_t})\Big)^m e_{\bf n} {\bf n}^{\bf z} \prod_{i=1}^t\underline{\bm{\gamma}}^{n_i{\bf g}_i}\\&=\Big(\sum_{{\bf i}} a_{\bf i}n_1^{i_{01}}\cdots n_t^{i_{0t}}\beta_1^{n_1i_{11}}\cdots \beta_1^{n_ti_{1t}}\cdots \beta_p^{n_1i_{p1}}\cdots \beta_p^{n_ti_{pt}}\Big)^m e_{\bf n} {\bf n}^{\bf z} \prod_{i=1}^t\underline{\bm{\gamma}}^{n_i{\bf g}_i}\\&= \sum_{{\bf b}, {\bf l}}p_{{\bf b}, {\bf l}, {\bf g}, {\bf z}}{\bf n}^{\bf l}{\underline{\bm{ \gamma}}}^{n_1{\bf b}_1}\cdots{\underline{\bm{ \gamma}}}^{n_t{\bf b}_t}e_{\bf n},
 \end{split}   
\end{align}
where the coefficients $p_{{\bf b}, {\bf l}, {\bf g}, {\bf z}} \in K$ and let ${\bf l}=(l_1,\ldots, l_t)$.
Observe that 
\[{\bf n}^{\bf l}={n}_1^{l_1}\cdots {n}_t^{l_t}, \]
where each $l_i (i=1,\ldots, t)$ satisfies the condition $0\leq l_i<k_i+mD$.
The vector ${\bf b}=({\bf b}_1,\ldots, {\bf b}_t)$ is chosen so that for each ${\bf b}_i=(b_{1i},\ldots, b_{pi})$, we have $b_{ji}$ having at most $Dm+g_{ji}$ possibilities for $j=1,\ldots, p$. Note that the tuple ${\bf b}_i$ satisfies the condition
\[b_{1i}+\cdots+b_{pi}\leq h_i+mD.\] 
So ${\bf b}, {\bf l}$ runs over the vectors $({\bf b}_1,\ldots, {\bf b}_t)\in (\Z^p_{\geq 0})^{t}$ and $(l_1,\ldots, l_t)\in (\Z_{\geq 0})^t$ respectively with the above condition.
Let 
\begin{equation}\label{m1}
M_1:=\prod_i^t\binom{p+h_i+mD}{p}(k_i+mD).    
\end{equation}
Note that $M_1$ represents the number of monomials of the form 
\[X_{1}^{l_1}\cdots X_{t}^{l_t}T_{11}^{b_{11}}\cdots T_{p1}^{b_{p1}}\cdots T_{1t}^{b_{1t}}\cdots T_{pt}^{b_{pt}},\] with non-negative integers $l_i<k_i+mD$ and $b_{1i}+\cdots+b_{pi}\leq h_i+mD$ for all $i=1,\ldots, t$. So, the number of nonzero terms on the right side of \eqref{eq 7} is less than or equal to $M_1$. Next, we choose an ordering for the $M_1$ terms of the form ${\bf n}^{\bf l}{\underline{\bm{ \gamma}}}^{n_1{\bf b}_1}\cdots{\underline{\bm{ \gamma}}}^{n_t{\bf b}_t}e_{\bf n},$ with $0\leq l_i<k_i+mD$ and $b_{1i}+\cdots+b_{pi}\leq h_i+mD$. Denote $M_1$ tuples $({\bf b}, {\bf l})$ after reordering  by $({\bf b}^1, {\bf l}^1), \ldots, ({\bf b}^{M_1}, {\bf l}^{M_1})$. Here, by ${\bf b}^j$ for $j=1,\ldots,M_1$, we mean the tuple 
\[({\bf b}_1^j,\ldots, {\bf b}_t^j)=\Big((b_{11}^j,\ldots, b_{p1}^j),\ldots, (b_{1t}^j,\ldots, b_{pt}^j)\Big).\]

The second term in equation \eqref{eq 4} is ${\bf n}^{\bf z}\prod_{i=1}^t\underline{\bm{\gamma}}^{n_i{\bf g}_i}H({\bf n})$. Observe that $H({\bf n})$ may be expressed as a sum of terms of the form ${\bf n}^{\bf v}\alpha_{i1}^{n_1}\cdots \alpha_{it}^{n_t}$, for suitable ${\bf v}$ and $\alpha_{ij}$'s in  $\Gamma$. So, the second term on the right side of \eqref{eq 4} can be written as a linear combination of terms of the form ${\bf n}^{{\bf }}\prod_{i=1}^t\underline{\bm{\gamma}}^{n_i{\bf g}_i}\bm{\alpha}^{\bf n}$, for suitable ${\bf g}, {\bf l}$ and  $\bm{\alpha}$. In particular, it is of the form ${\bf n}^{\bf v}\bm{\alpha}^{\bf n}$ for suitable quantities ${\bf v} \in \N^t$ and $\bm{\alpha} \in \Gamma$. Let $M_2$ denote the number of such terms. We also give an ordering for the $M_2$-mentioned terms. After ordering, let the $M_2$ tuples $({\bf g}, {\bf l})$ be 
\[({\bf g}^{M_1+1}, {\bf l}^{M_1+1}),\ldots, ({\bf g}^{N}, {\bf l}^{N}),\] where  $N=M_1+M_2$.
So $\Psi_{{\bf g},{\bf z}}({\bf n})$ is a linear combination of at most $N$ non-zero terms of the mentioned type.
Fix the point 
\[{\bf x}({\bf n})=(x_1({\bf n}), \ldots, x_{N}({\bf n}))\]
having $N$ coordinates, whose first $M_1$ coordinates are given by
\begin{align*}
{\bf n^l}^{1}{\underline{\bm{ \gamma}}}^{n_1{\bf b}_{1}^1}\cdots{\underline{\bm{ \gamma}}}^{n_t{\bf b}_{t}^1}e_{\bf n}, \ldots, {\bf n^l}^{M_1}{\underline{\bm{ \gamma}}}^{n_1{\bf b}_{1}^{M_1}}\cdots{\underline{\bm{ \gamma}}}^{n_t{\bf b}_{t}^{M_1}}e_{\bf n},
\end{align*}
and the last $M_2$ coordinates of the point ${\bf x}({\bf n})$ are given by 
\[{\bf n}^{{\bf l}^{M_1+1}}\prod_{i=1}^t\underline{\bm{\gamma}}^{n_i{\bf g}_i^{M_1+1}}\bm{\alpha}^{\bf n},\ldots, {\bf n}^{{\bf l}^{N}}\prod_{i=1}^t\underline{\bm{\gamma}}^{n_i{\bf g}_i^{N}}\bm{\alpha}^{\bf n}.\]
Now \eqref{eq 7} can be written as
\[V_1({\bf n})^me_{\bf n}{\bf n}^{\bf z}\prod_{i=1}^t\underline{\bm{\gamma}}^{n_i{\bf g}_i}= A_{{\bf g}, {\bf z}, 1} x_1({\bf n})+\cdots+A_{{\bf g}, {\bf z}, M_1} x_{M_1}({\bf n}).\]
Note that the coefficients $A_{{\bf g}, {\bf z}, i}$ for $i=1,\ldots, M_1$ are the same as the coefficients $p_{{\bf b}, {\bf l}, {\bf g}, {\bf z}}$ in \eqref{eq 7} in a suitable order.
Also,
\[{\bf n}^{\bf z}\prod_{i=1}^t\underline{\bm{\gamma}}^{n_i{\bf g}_i}H({\bf n})=A_{{\bf g}, {\bf z}, M_1+1} x_{M_1+1}({\bf n})+\cdots+A_{{\bf g}, {\bf z}, N} x_{N}({\bf n}).\]
Since by our assumption $e_{\bf n} \in \mathcal{O}_{K, S}$, the coordinates of the point ${\bf x}({\bf n})$ are $S$-integers for all ${\bf n} \in \mathcal{M}$.
Further, we define an ordering for the vectors
\[({\bf g}, {\bf z})\in {(\Z^p_{\geq 0}})^{t}\times \in {(\Z_{\geq 0}})^{t}\] with 
\[g_{1i}+\cdots+g_{pi} \leq h_i \;\;\;  \mbox{ and} \;\;\; z_i<k_i \;\;\; \mbox{ for every } \; i=1,\ldots, t.\] Let $M$ be the number of such tuples $({\bf g}, {\bf z})$. Then 
\[M:=\prod_{i=1}^t\binom{p+h_i}{p}\cdot k_i.\]
Since $m>0$, from \eqref{m1} it is clear that $M<M_1$.
\par If $({\bf g}^j, {\bf z}^j)$ is the $j$-th vector with respect to the chosen ordering, we put 
\begin{equation}\label{eq 8}
L_j(X_1,\ldots, X_N)=\sum_{i=1}^{N} A_{{\bf g}^j, {\bf z}^j, i}X_i, \hspace{ 1cm}j=1,\ldots, M.    
\end{equation}
Note that $\Psi_{{\bf g}^j, {\bf z}^j}({\bf n})= L_j(x_1({\bf n}
),\ldots, x_N({\bf n}))$. Next, we will show that the linear forms 
\[L_1(X_1, \ldots, X_{M_1}, 0, \ldots, 0), \ldots, L_M(X_1, \ldots, X_{M_1}, 0, \ldots, 0)\] are linearly independent.
If $({\bf g}^j, {\bf z}^j)$ is the $j$-th tuple in the given order, then from \eqref{eq 8}, we have 
\[L_j(x_1({\bf n}), \ldots x_{M_1}({\bf n}), 0, \ldots, 0)=V_1({\bf n})^me_{\bf n}{\bf n}^{{\bf z}^j}\prod_{i=1}^t\underline{\bm{\gamma}}^{{n_i{\bf g}_i^j}}.\] Suppose that the linear forms are linearly dependent, then there exists a linear relation for all ${\bf n} \in \N^t$ of the form 
$$\sum_{{\bf g}^j, {\bf z}^j}c_{{\bf g}^j, {\bf z}^j} {\bf n}^{{\bf z}^j}\prod_{i=1}^t\underline{\bm{\gamma}}^{{n_i{\bf g}_i^j}}V_1({\bf n})^me_{\bf n}=0,$$ with not all $c_{{\bf g}^j, {\bf z}^j}$ equal to $0$. By our assumption, $V_1({\bf n})^me_{\bf n}$ is non-zero for all but finitely many ${\bf n}$ and $\beta_i$ are multiplicatively independent, no ratio of two terms of the form $\underline{\gamma}^{n_i{\bf g}_i^j}$ can be a root of unity for two distinct values of ${\bf g}^j$. Therefore $\sum_{{\bf g}^j, {\bf z}^j}c_{{\bf g}^j, {\bf z}^j} {\bf n}^{{\bf z}^j}\prod_{i=1}^t\underline{\bm{\gamma}}^{{n_i{\bf g}_i}^j}$ is nonzero for infinitely many ${\bf n}$. This gives a contradiction. Hence, our claim. 
\par
Renumbering the first $M_1$ terms, if necessary, and using the above claim, we may assume that $L_1,\ldots, L_M, X_{M+1},\ldots, X_N$ are linearly independent.
\par

Let us now define the linear forms $L_{w, j}({\bf X}) \in K[X_1,\ldots, X_N]$ in $N$ variables for $(w, j) \in S\times \{1,\ldots, N\}$. For the fixed $v$ and $1\leq j\leq M$, put 
\[L_{v,j}({\bf X})=L_j({\bf X}).\]
For all other pairs $(w, j) \in S\times\{1,\ldots, N\}$, put
\[L_{w,j}({\bf X})=X_j.\]
Observe that the linear forms defined above are linearly independent for each $w \in S$. Now we apply the subspace theorem for this choice of linear forms. For that, consider the double product 
\begin{equation}\label{eq 9}
\log  \Big(\prod_{w\in S}\prod_{j=1}^N {|L_{w, j}(x_1({\bf n}),\ldots,x_{N}({\bf n}))|_{w}}\Big).  
\end{equation}
We know that for $j\leq M_1$, $x_j({\bf n})$ are of the form ${\bf n^l}^{j}{\underline{\bm{ \gamma}}}^{n_1{\bf b}_{1}^j}\cdots{\underline{\bm{ \gamma}}}^{n_t{\bf b}_{t}^j}e_{\bf n}$ for a suitable vector $({\bf b}, {\bf l})$ depending on $j$. So in this case, $x_j({\bf n})=0$ if and only if $e_{\bf n}$ vanishes. Hence, by our assumption, this will happen only for finitely many ${\bf n}$. We disregard this finite set, so we assume that  $x_j({\bf n})\neq 0$ for $j=1,\ldots, M_1$. We rewrite \eqref{eq 9} as,
\begin{equation}\label{eq 10}
\log \left(\left(\prod_{w\in S}\prod_{j=1}^N {|x_j({\bf n})|_{w}}\right)\left(\prod_{j=1}^M \frac{|L_{v, j}(x_1({\bf n}),\ldots,x_{N}({\bf n}))|_{v}}{|x_j({\bf n})|_{v}}\right)\right).  
\end{equation}
We apply the subspace theorem to the vectors $(x_1({\bf n}),\ldots,x_{N}({\bf n}))$, for ${\bf n} \in \mathcal{M}$ in the statement of the proposition, and by our assumption, this $\mathcal{M}$ is infinite. Note that all the coordinates of these vectors are $S$-integers. 
\par
We have that the terms $x_j({\bf n})$ are either of the form ${\bf n^l}^{j}{\underline{\bm{ \gamma}}}^{n_1{\bf b}_{1}^j}\cdots{\underline{\bm{ \gamma}}}^{n_t{\bf b}_{t}^j}e_{\bf n}$ (for $j\leq M_1$) or of the form  
${\bf n}^{{\bf l}^j}\bm{\alpha}^{\bf n} $ (for $M_1<j\leq N$) for suitable ${\bf l}$ and $S$-units $\bm{\alpha}$ depending on $j$. Let 
\[L=\max_{j}\{l_1^{j}+\cdots+ l_t^{j}\},\]
where we consider the exponents of ${\bf n}$ in all the $N$ coordinates of the point ${\bf x( n)}$. 
Upon considering the product, the $S$-unit part vanishes by the product formula. Using the fact that $e_{\bf n} \in \mathcal{O}_{K, S}$ and $\max({\bf n})$ is an integer, we have
\begin{align}\label{eq 11}
\begin{split}
&\log \left(\prod_{w \in S}\prod_{j=1}^N {|x_j({\bf n})|_{w}}\right)\\&=\log \left(\prod_{w\in S}\prod_{j=1}^{M_1} |{{\bf n^l}^{j}{\underline{\bm{ \gamma}}}^{n_1{\bf b}_{1}^j}\cdots{\underline{\bm{ \gamma}}}^{n_t{\bf b}_{t}^j}e_{\bf n}|_{w}}\right)+\log \left(\prod_{w\in S}\prod_{j=M_1+1}^N {|{\bf n}^{{\bf l}^j}\bm{\alpha}^{\bf n} |_{w}}\right)\\& \leq \log \left(\prod_{w\in S}\prod_{j=1}^{M_1} { (\max({\bf n}))^L|e_{\bf n}|_{w}}\right)+\log \left(\prod_{w\in S}\prod_{j=M_1+1}^N {(\max({\bf n}))^L}\right)\\&\leq
NL\log (\max({\bf n}))+ \log \Bigg(\prod_{w\in S}\prod_{j=1}^{M_1}|e_{\bf n}|_{w}\Bigg) \\& \leq NL\log (\max({\bf n}))+ M_1 h(e_{\bf n})
\end{split}
\end{align}
where ${\bf l}$ and ${\bf b}$ depending on $j$.
Now for $j=1,\ldots, M$, 
\begin{equation*}
\log |x_j({\bf n})|_{v}= \log |e_{\bf n}|_v+\log|{\bf n}^{{\bf l}^j}|_v,    
\end{equation*}
for suitable ${\bf l}^j$, depending on $j$. Here we used the fact that $|{\underline\gamma}^{n_i{\bf b}_i}|_v=1$ for $i=1,\ldots, t$.
Consider the second term
 \begin{align}\label{eq12}
 \begin{split}
&\log \left(\prod_{j=1}^M \frac{|L_{v, j}(x_1({\bf n}),\ldots,x_{N}({\bf n}))|_{v}}{|x_j({\bf n})|_{v}}\right)\\ &= \sum_{j=1}^M \Bigg(\log (|L_{v, j}(x_1({\bf n}),\ldots,x_{N}({\bf n}))|_{v})-\log |x_j({\bf n})|_{v} \Bigg)\\&=\sum_{j=1}^M \Bigg(\log |\Psi_{{\bf g}^j, {\bf z}^j}({\bf n})|_v -(\log |e_{\bf n}|_v+l^j \log|(\max({\bf n}))|_v)\Bigg)\\& \leq M\Big(c_3\max({\bf n})\cdot m \log \delta+2L\log (\max({\bf n}))\Big).
 \end{split}
 \end{align}
Finally, combining \eqref{eq 11} and \eqref{eq12} for infinitely many ${\bf n} \in \mathcal{M}$ to evaluate the double product \eqref{eq 10},
\begin{align}\label{eq13}
\begin{split}
    &\log  \Big(\prod_{w\in S}\prod_{j=1}^N {|L_{w, j}(x_1({\bf n}),\ldots,x_{N}({\bf n}))|_{w}}\Big)\\&\leq  M\Big(c_3\max({\bf n})\cdot m \log \delta+2L\log (\max({\bf n}))\Big)+ NL\log (\max({\bf n}))+ M_1 h(e_{\bf n}).
    \end{split}
\end{align}
We have $e_{\bf n}=\frac{U({\bf n})}{V({\bf n})}$, 
\[h(e_{\bf n})=h\Bigg(\frac{U({\bf n})}{V({\bf n})}\Bigg) \leq h(U({\bf n}))+h(V({\bf n}))\leq \max({\bf n})C_1,\]
for large values of $\max({\bf n})$, and $C_1$ depends only on $U, V$. Using this in \eqref{eq13}, we find 
\begin{align}\label{eq14}
\begin{split}
    &\log  \Big(\prod_{w\in S}\prod_{j=1}^N {|L_{w, j}(x_1({\bf n}),\ldots,x_{N}({\bf n}))|_{w}}\Big)\\&\leq  (C_1M_1+c_3Mm \log \delta)\max({\bf n})+3NL\log (\max({\bf n})).
    \end{split}
\end{align}
Define $C_2=C_1/(-\log \delta)$. So $C_2$ is a positive real number that depends only on $U$ and $V$. Now we impose conditions on the positive integers $m,h_i,k_i$ as follows: choose $m>2C_2/c_3$ and $k_i>3mD$ for $i=1,\ldots, t$. This will give $c_3mk_i>2C_2k_i>\frac{3}{2}C_2(k_i+mD)>C_2(k_i+mD)$. Note that the function $\binom{p+y}{p}$ is a polynomial in $y$ of degree $p$. So,
\begin{equation}\label{binom}
\prod_{i=1}^t\binom{p+h_i}{p}\cdot c_3m k_i> C_2\prod_i^t\binom{p+h_i+mD}{p}(k_i+mD)
\end{equation} 
for large values of $h_i$. Thus, for fixed $m, D, C_2, k_i, p$ with $m>2C_2/c_3$ and $k_i>3mD$, both sides contain a product of polynomials in $h_i$ ($i=1,\ldots, t$) of degree $p$ with the leading coefficient on the left being larger than the leading coefficient on the right. Therefore, we may choose $h_i$'s large enough so that \eqref{binom} is satisfied. This inequality implies that $c_3Mm>C_2 M_1$ for large $h_i$'s. Substituting the value of $C_2$ here, we obtain $C_1M_1<-c_3Mm \log \delta$. 

Also in \eqref{eq14}, $N, L$ are fixed integers and for large values of $\max({\bf n})$ we have $\log(\max({\bf n}))/\max({\bf n})$ tends to $0$. So we can find a constant $C_3>0$, independent of $\max({\bf n})$, such that
\begin{equation}\label{eq15}
 \log  \Big(\prod_{w\in S}\prod_{j=1}^N {|L_{w, j}(x_1({\bf n}),\ldots, x_{N}({\bf n}))|_{w}}\Big)<-C_3\max({\bf n}),   
\end{equation}
for large values of $\max({\bf n})$. 
\par
Since each coordinate of the point ${\bf x}({\bf n})$ has exponential growth at most, we have $h({\bf x}({\bf n})) \leq C_4(\max({\bf n}))$ with $C_4>0$, independent of $\max({\bf n})$. Then \eqref{eq15} implies that
\[ \log  \Big(\prod_{w\in S}\prod_{j=1}^N {|L_{w, j}(x_1({\bf n}),\ldots,x_{N}({\bf n}))|_{w}}\Big)<-\frac{C_3}{C_4}h({\bf x}({\bf n})).\]
Now we can apply the subspace theorem with $\varepsilon=\frac{C_3}{C_4}$, which will give a non-trivial linear relation of the form 
\begin{equation}\label{eq16}
 E_1x_1({\bf n})+\cdots+E_Nx_N({\bf n})=0,   
\end{equation}
with $E_i \in K$ for $i=1,\ldots, N$ not all zero, valid for infinitely many ${\bf n}\in \mathcal{M}$. 
\par 
Recall that for $j\leq M_1$,  $x_j({\bf n})$ are of the form ${\bf n^l}^{j}{\underline{\bm{ \gamma}}}^{n_1{\bf b}_{1}^j}\cdots{\underline{\bm{ \gamma}}}^{n_t{\bf b}_{t}^j}e_{\bf n}$ and for $M_1<j\leq N$ they are of the form  
${\bf n}^{{\bf l}^j}\bm{\alpha}^{\bf n} $ for suitable ${\bf l}$ and $S$-units $\bm{\alpha}$ depending on $j$. 
We rewrite \eqref{eq16} as
\[E_1x_1({\bf n})+\cdots+E_{M_1}x_{M_1}({\bf n})=E_{M_1+1}x_{M_1+1}({\bf n})+\cdots+E_Nx_N({\bf n}).\]
Thus, we obtain a relation 
\[e_{\bf n}E({\bf n})=B({\bf n}),\]
for infinitely many ${\bf n} \in \mathcal{M}$, with multi-recurrences $E({\bf n}), B({\bf n})$ with roots lie in $\Gamma$. In addition, all the roots of $E({\bf n})$ lie in $\Gamma^*$ generated by $\beta_1,\ldots, \beta_p$. 
Observe that if $E_i=0$ for all $i=1,\ldots, M_1$, then the recurrence $B({\bf n})$ vanishes for an infinite sequence of integers, which is false. Hence $E_i$ cannot be zero for all $i=1,\ldots, M_1$. Thus, $E({\bf n})$ is a non-zero recurrence with roots in $\Gamma^*$.
\par 
We have $e_{\bf n}=\frac{U({\bf n})}{V({\bf n})}$, so
\[U({\bf n})E({\bf n})=B({\bf n})V({\bf n}),\]
for infinitely many ${\bf n} \in \mathcal{M}$, where all four recurrences $U, E, B$ and  $V$ have their roots in $\Gamma$. Also, this relation holds identically. By Lemma \ref{lem2.2}, we get a relation 
\[ue=bv\]
in the ring $\C[X_1,\ldots, X_t, T_{11}^{\pm}, \ldots, T_{1t}^{\pm}, \ldots, T_{r1}^{\pm}, \ldots, T_{rt}^{\pm}]$. By assumption, $u$ and $v$ are co-prime. So $v$ must divide $e$.
\par
Laurent polynomial $e\in \C[X_1,\ldots, X_t, T_{11}^{\pm}, \ldots, T_{1p}^{\pm}, \ldots, T_{r1}^{\pm}, \ldots, T_{rp}^{\pm}]$. It  follows that, $v=f\rho$, where $\rho $ is a product of powers of \[T_{11}, \ldots, T_{1t}, \ldots, T_{r1}, \ldots, T_{rt}\] and \[f\in \C[X_1,\ldots, X_t, T_{11}^{\pm}, \ldots, T_{1p}^{\pm}, \ldots, T_{r1}^{\pm}, \ldots, T_{rp}^{\pm}].\] This implies that all roots of $V({\bf n})$ have the same $v$-adic absolute value, which gives a contradiction. This completes the proof of Proposition \ref{prop}.
\end{proof} 
\subsection{Proof of Theorem \ref{thm1}}
We assume that $U({\bf n})$ and $V({\bf n})$ are co-prime. If not, we simplify the fraction $ U({\bf n})/V({\bf n})$ for the condition of co-primality. If $V({\bf n})$ has only one root, then $V({\bf n})=P({\bf n})\bm {\alpha^n}$, where $P$ is a polynomial, and $\bm{\alpha}$ is the only root of $V$. So, we get $P({\bf n})$ such that $P({\bf n})U({\bf n})/P({\bf n})\bm{\alpha^n}$ and $P({\bf n})\bm{\alpha^n}/P({\bf n})$ are also multi-recurrences. So, if $V$ has only one root, then Theorem \ref{thm1} holds. 

Now suppose that $V$ has more than one root. So, we may apply Proposition \ref{prop} by choosing the appropriate $K$ and $S$. We find that $\mathcal{M}$ is finite, which contradicts the assumptions of Theorem \ref{thm1}. This completes the proof of Theorem \ref{thm1}.\qed

Next, to deduce the general case Corollary \ref{cor1} from Theorem \ref{thm1}, we use specialisation arguments developed by van der Poorten and Rumely (\cite{Rumely}).  The following lemma we adopt to prove this specialisation part. 
\begin{lemma}[\cite{Rumely}]\label{lem2}
Let $\mathcal{O}$ denote a finitely generated subring of $\C$. Let $\delta \in \mathcal{O}$ be non-zero and let $\Gamma$ be a finitely generated torsion-free subgroup of $\mathcal{O^{\times}}$. Then there exists a ring homomorphism $\phi: \mathcal{O}\rightarrow  \bar{\Q}$ such that $\phi(\delta)\neq 0$ and the restriction of $\phi $ to $\Gamma$ is injective.
\end{lemma}

\subsection{Proof of Corollary \ref{cor1}} Assume that the set $\mathcal{M}$ is the set of integers that satisfy the conditions of Corollary \ref{cor1}. We let $\mathcal{O}$ denote the ring generated over $\mathcal{R}$ by all coefficients, bases of roots, and their respective reciprocals of both $U$ and $V$. We denote by $\Gamma$ the group generated by the bases for the roots of $U$ and $V$. By assumption, it is a torsion-free group, and we denote the generators of $\Gamma$ by $\gamma_1, \ldots, \gamma_t$. 

Using the Lemma \ref{lem2.2}, we may define an isomorphism that associates the variable $X_j (j=1,\ldots, t)$ with the function $(n_1,\ldots, n_t)\mapsto n_j$ and the variables $T_{ij} (i=1,\ldots,r; \hspace{0.1cm} j=1,\ldots, t)$ with the exponential function $(n_1,\ldots, n_t)\mapsto \gamma_i^{n_j}$. Denote polynomials \[u, v \in \C[X_1,\ldots, X_t, T_{11}^{\pm}, \ldots, T_{1t}^{\pm}, \ldots, T_{r1}^{\pm}, \ldots, T_{rt}^{\pm}] \] corresponding to multi-recurrences $U({\bf n}), V({\bf n})$, respectively. 
Note that the units in the ring $\C[X_1,\ldots, X_t, T_{11}^{\pm}, \ldots, T_{1t}^{\pm}, \ldots, T_{r1}^{\pm}, \ldots, T_{rt}^{\pm}] $  are precisely the terms 
\[qT_{11}^{a_{11}}\cdots T_{1t}^{a_{1t} }\cdots T_{r1}^{a_{r1}} \cdots T_{rt}^{a_{rt}}\]
with $q \in \C$ and $a_{ij} \in \Z$. Assume that $u$ and $v$ are co-prime and that $V$ is not a unit multiple of an element of $\C[X_1,\ldots, X_t]$. We may assume that both $u,v$ lie in the ring
\[\C[X_1,\ldots, X_t, T_{11}, \ldots, T_{1t}, \ldots, T_{r1}, \ldots, T_{rt}]\] by multiplying by a suitable unit such that both are co-prime there and $V$ has more than one term as a polynomial in $T_{11}, \ldots, T_{rt}$. Hence, there exists a variable, say $T_{11}$, appearing in the terms of $V$ with at least two different degrees. Also, suppose that $u,v$ lies in the ring $\mathcal{O}[X_1,\ldots, X_t, T_{11}, \ldots, T_{1t}, \ldots, T_{r1}, \ldots, T_{rt}]$.
 \par
Now consider the resultant $\omega(X_1,\ldots, X_t, T_{12},\ldots,  T_{1t}, \ldots, T_{r1}, \ldots, T_{rt})$ of $u, v$ with respect to $T_{11}$. As $u$ and $v$ are co-prime, it is clear that the resultant is non-zero and has coefficients in $\mathcal{O}$. To apply Lemma \ref{lem2}, we let $\delta$ be the product of the non-zero coefficients of $\omega$ and of $u,v$. Let $\phi$ be a map from $\mathcal{O}$ to  $\bar{\Q}$ as in Lemma \ref{lem2}. It is easy to verify that $\phi(\gamma_i)$ are multiplicatively independent.  If not, then we get a contradiction to the fact that $\gamma_i$ are multiplicatively independent for $i=1,\ldots, t$.
\par
Consider the specialisations $\phi(u)$ and $\phi(v)$. These are polynomials in the ring $\bar{\Q}[X_1,\ldots, X_t, T_{11}, \ldots, T_{1t}, \ldots, T_{r1}, \ldots, T_{rt}]$ and are co-prime with respect to $T_{11}$. Here, we used the fact that the resultant of $u, v$ is equal to the resultant of $\phi(u)$, $\phi(v)$, and is non-zero. By the initial choice of $T_{11}$, and the non-vanishing of $\phi$ on the coefficients, we get $\phi(v)$ also contains at least two terms. We may write 
\[\phi(u)=du_1 \text{ and  } \phi(v)=dv_1,\]
where $d, u_1, v_1 \in \bar{\Q}[X, T_{11}, \ldots, T_{rt}]$ and $u_1, v_1$ are co-prime. It is obvious that $d$ is independent of $T_{11}$ and $v_1$ contains at least two terms with respect to $T_{11}$. 
\par 
Again using Lemma \ref{lem2.2}, we associate $u_1, v_1$ to co-prime multi-recurrences $\tilde{U}, \tilde{V}$ with algebraic roots and coefficients. Here we associate the variable $X_j (j=1,\ldots, t)$ the function $(n_1,\ldots, n_t)\mapsto n_j$ and the variables $T_{ij} (i=1,\ldots,r; \hspace{0.1cm} j=1,\ldots, t)$ with the exponential function $(n_1,\ldots, n_t)\mapsto \gamma_i^{n_j}$. As $\phi$ is injective on $\Gamma$ and $v_1$ contains at least two terms, $\tilde{V}$ has at least two roots. In addition, the bases for roots of these recurrences generate a torsion-free subgroup. By our assumption, $\tilde{V}=0$ only for finitely many tuples ${\bf n} \in \mathcal{M}$. We may disregard this finite set. 
\par 
Then 
\[\frac{\tilde{U}({\bf n})}{\tilde{V}({\bf n})}=\phi\Bigg(\frac{U({\bf n})}{V({\bf n})}\Bigg) \in \phi(\mathcal{R)},\]
for ${\bf n} \in \mathcal{M}$. Since $\phi(\mathcal{R})$ is a finitely generated subring of a number field. By assumption $\mathcal{M}$ is infinite, and $\tilde{V}$ has at least two roots, this will give a contradiction to Proposition \ref{prop}. Hence, the proof.
\qed
\section*{Acknowledgement} 
First author's research is supported by a UGC fellowship (Ref No. 221610077314). 

{\bf Declarations}: The authors have no relevant financial or non-financial interests to disclose. All authors contributed equally to this work. All authors read and approved the final manuscript.\\

{\bf Data availability statements:} There are no data associated for this work.

\end{document}